\documentclass[11pt,a4paper]{article}
\usepackage[T1]{fontenc}
\usepackage[utf8]{inputenc}
\usepackage{lmodern}
\usepackage{amsmath,amssymb,amsthm}
\usepackage{microtype}
\usepackage[margin=30mm]{geometry}
\usepackage{xcolor}
\usepackage[colorlinks=true,linkcolor=blue!50!black,citecolor=blue!50!black,urlcolor=blue!50!black]{hyperref}
\hypersetup{pdftitle={ Linear hypergraphs without triangles and wickets via finite geometry},pdfauthor={Benjamin Móricz, Zoltan Lorant Nagy}}
\newtheorem{theorem}{Theorem}[section]
\newtheorem{lemma}[theorem]{Lemma}
\newtheorem{proposition}[theorem]{Proposition}
\newtheorem{corollary}[theorem]{Corollary}
\newtheorem{conjecture}[theorem]{Conjecture}
\theoremstyle{definition}
\newtheorem{definition}[theorem]{Definition}
\newtheorem{construction}[theorem]{Construction}

\newtheorem{remark}[theorem]{Remark}

\newcommand{\F}{\mathbb{F}}
\newcommand{\PG}{\mathrm{PG}}
\newcommand{\AG}{\mathrm{AG}}
\newcommand{\cH}{\mathcal{H}}
\newcommand{\cP}{\mathcal{P}}
\newcommand{\W}{\mathcal{W}}
\newcommand{\T}{\mathcal{T}}
\newcommand{\ex}{\mathrm{ex}_L}
\newcommand{\arx}[1]{\href{https://arxiv.org/abs/#1}{arXiv:#1}}
\title{Linear hypergraphs without triangles and wickets via finite geometry}
\author{Benjamin M\'oricz\thanks{ELTE E\"otv\"os Lor\'and University, Budapest, Hungary. E-mail: \texttt{moriczben@student.elte.hu}}
\and Zolt\'an L\'or\'ant Nagy\thanks{  ELTE E\"otv\"os Lor\'and University, Budapest, Hungary. Supported by the J\'anos Bolyai Scholarship of the Hungarian Academy of Sciences and by the NRDI EXCELLENCE-24 grant no.~151504. E-mail: \texttt{zoltan.lorant.nagy@ttk.elte.hu}}}
\date{}

\begin{document}
\maketitle

\begin{abstract}
What is the maximum number of edges in an $n$-vertex $r$-uniform hypergraph in which every five edges span at least $5r-5$ vertices? Denote this maximum by $f_r(n,5r-6,5)$. For $r=3$ this is the $(9,5)$-problem, for which Gowers and Long conjectured an upper bound of the form $O(n^{2-c})$. In a linear hypergraph the configurations to be avoided are the triangle and the wicket, the latter being formed by three rows and two columns of a grid. We show that for $q\equiv1\pmod 3$, every cap of the affine space $\AG(d,q)$ provides a linear triple system without triangles and wickets, and via Glynn's cap in $\AG(5,4)$ we obtain
\[ f_3(n,9,5)=\Omega(n^{1.69}).\]
It also follows that a bound of the form $O(n^{2-c})$ in the $(9,5)$-problem would imply an exponential upper bound on the size of caps in these spaces. For every fixed $r\ge 4$ we prove $f_r(n,5r-6,5)=\Omega_r(n^{5/3+\varepsilon_r})$ with an explicit $\varepsilon_r>0$. Here the main tool is a family of caps in which every five coplanar points lie on a parabola.


\end{abstract}

\section{Introduction}

One of the central problems of extremal hypergraph theory, initiated by Brown, Erd\H{o}s and S\'os \cite{BES} in the early seventies, asks how many edges a hypergraph may have if no small vertex set contains many of its edges.

\begin{definition}
Let $f_r(n,v,e)$ denote the maximum number of edges in an $r$-uniform hypergraph on $n$ vertices in which no $e$ distinct edges are contained in a set of $v$ vertices. A $3$-uniform hypergraph with this property is also called \emph{$(v,e)$-free}.
\end{definition}

Brown, Erd\H{o}s and S\'os proved that
\begin{equation}\label{eq:BES}
\Omega\left(n^{\frac{er-v}{e-1}}\right)=f_r(n,v,e)=O\left(n^{\left\lceil\frac{er-v}{e-1}\right\rceil}\right),
\end{equation}
where the lower bound comes from the deletion method. The first case which is not settled by \eqref{eq:BES} is the famous $(6,3)$-problem. Here Ruzsa and Szemer\'edi \cite{RSz} proved that
\[ n^{2-o(1)}\le f_3(n,6,3)=o(n^2). \]
The lower bound relies on Behrend's dense sets without $3$-term arithmetic progressions, while the upper bound is one of the first applications of the regularity method. Their theorem led to the conjecture that
\begin{equation}\label{eq:BESconj}
n^{2-o(1)}\le f_r(n,e(r-2)+3,e)=o(n^2) \qquad\text{for all fixed } r\ge 3,\ e\ge 3 .
\end{equation}
The upper bound is open already for $(r,v,e)=(3,7,4)$. The best general result towards it is due to S\'ark\"ozy and Selkow \cite{SS}, who showed that $f_r(n,e(r-2)+2+\lfloor \log_2 e\rfloor,e)=o(n^2)$; see also \cite{CGLS} for a recent improvement. As for the lower bound, Ge and Shangguan \cite{GeS} confirmed it for $e=4,5,7,8$, and recently Kong, Shangguan and Wang \cite{KSW} settled the case $e=6$. When $v$ is one less than in \eqref{eq:BESconj}, the order of magnitude is quadratic, and the asymptotics are known for five, six and seven edges by the work of Glock, Kim, Lichev, Pikhurko and Sun \cite{Glock}.

In this paper we take one step in the other direction, and study five edges on one more vertex than in \eqref{eq:BESconj}, that is, the function $f_r(n,5r-6,5)$. For $r=3$ this is the $(9,5)$-problem. The theorem of S\'ark\"ozy and Selkow gives $f_r(n,5r-6,5)=o(n^2)$. In this range, however, one expects much more. Motivated by a question of Loh on increasing sequences of triples, Gowers and Long \cite{GL} formulated the following conjecture.

\begin{conjecture}[Gowers, Long {\cite[Conjecture 4.11]{GL}}]\label{conj:GL}
For every $u$ there exists $c>0$ such that every $(u,u-4)$-free triple system on $n$ vertices has $O(n^{2-c})$ edges.
\end{conjecture}

The connection is the following. A sequence of triples from $[n]^3$ is called \emph{$2$-increasing} if for any two of its members, the later one is larger in at least two coordinates. The triples of such a sequence, viewed as the edges of a $3$-partite hypergraph, form a $(9,5)$-free triple system \cite[Proposition 4.10]{GL}. Hence a power saving in the $(9,5)$-problem would give a power saving in Loh's problem as well.

As for lower bounds, \eqref{eq:BES} gives $f_r(n,5r-6,5)=\Omega(n^{3/2})$. Shangguan and Tamo \cite{ST} improved \eqref{eq:BES} by a logarithmic factor whenever $\gcd(e-1,er-v)=1$, but in our case this greatest common divisor is $2$. For $r=3$, the order of magnitude $n^{3/2}$ is also attained by the linear triple systems of girth five of Lazebnik and Verstra\"ete \cite{LV}.

A hypergraph is \emph{linear} if any two of its edges have at most one common vertex. Linear $3$-uniform hypergraphs are also called linear triple systems. Three edges of a linear hypergraph form a \emph{triangle}, denoted by $\T$, if they meet pairwise in three distinct vertices.

\begin{figure}[ht]
\centering
\setlength{\unitlength}{1mm}
\begin{picture}(50,40)
\linethickness{0.7pt}
\put(5,5){\line(1,0){36}}
\put(5,18){\line(1,0){36}}
\put(5,31){\line(1,0){36}}
\put(9,1){\line(0,1){34}}
\put(22,1){\line(0,1){34}}
\multiput(9,5)(13,0){3}{\circle*{2}}
\multiput(9,18)(13,0){3}{\circle*{2}}
\multiput(9,31)(13,0){3}{\circle*{2}}
\put(8,37){$\mathbf{s}$}
\put(21,37){$\mathbf{t}$}
\put(43,30){$\mathbf{u}_1$}
\put(43,17){$\mathbf{u}_2$}
\put(43,4){$\mathbf{u}_3$}
\end{picture}
\caption{The $3$-uniform wicket. The letters refer to the directions of the edges in Construction~\ref{constr}.}
\label{fig:wicket}
\end{figure}
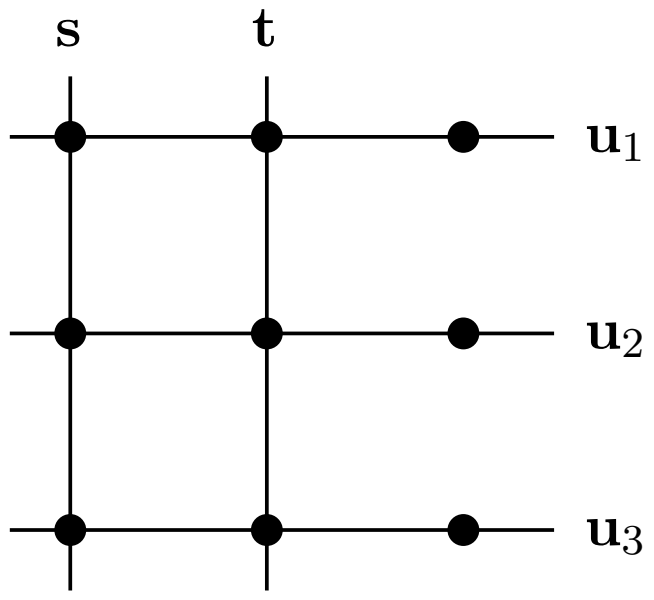

\begin{definition}\label{def:wicket}
The $r$-uniform \emph{wicket} $\W=\W_r$ consists of two disjoint edges, called the \emph{columns}, and three pairwise disjoint edges, called the \emph{rows}, such that each row meets each column in exactly one vertex; see Figure~\ref{fig:wicket}.
\end{definition}

The wicket spans $5r-6$ vertices. In fact, triangles and wickets are the only obstructions in linear hypergraphs: if five edges of a linear $r$-uniform hypergraph are contained in a set of $5r-6$ vertices, then they contain a triangle or form a wicket (Lemma~\ref{lem:five}). Thus, writing $\ex^{(r)}(n,\mathcal F)$ for the maximum number of edges in a linear $r$-uniform hypergraph on $n$ vertices that contains no member of $\mathcal F$, we have
\begin{equation}\label{eq:reduction}
f_r(n,5r-6,5)\ge \ex^{(r)}(n,\{\T,\W\}).
\end{equation}

The wicket was brought into focus by Gy\'arf\'as and S\'ark\"ozy \cite{GyS}, who studied the linear Tur\'an number of small triple systems and singled out the wicket as the most intriguing case with at most five edges. Solymosi \cite{Sol} confirmed their conjecture by showing $\ex^{(3)}(n,\W)=o(n^2)$. It is also conjectured that $\ex^{(3)}(n,\W)=n^{2-o(1)}$, see \cite{Sol,FS}. This does not contradict Conjecture~\ref{conj:GL}, since a wicket-free triple system may contain triangles. If we add the third column to a $3$-uniform wicket, we get the $3\times 3$ grid. Grids in linear hypergraphs were investigated by F\"uredi and Ruszink\'o \cite{FR}, motivated by superimposed codes and union-free families. They constructed, for every $r\ge4$, linear $r$-uniform hypergraphs of asymptotically maximum size without an $r\times r$ grid, and they also treated the case when both grids and triangles are forbidden. For $r=3$, the first grid-free linear triple systems with $\Omega(n^2)$ edges were given by Gishboliner and Shapira \cite{GSh}; see also \cite{SolGrid,Poh}. The behaviour of the wicket is therefore rather different from that of the grid: one more edge changes the extremal function from $o(n^2)$ to $\Theta(n^2)$.

F\"uhrer and Solymosi \cite{FS} discovered that dense wicket-free triple systems can be built from cap sets. Recall that a \emph{cap} is a point set in an affine or projective space with no three points on a line. From the largest known caps of $\AG(d,3)$ they derived $\ex^{(3)}(n,\W)=\Omega(n^{1.544})$. Another source of examples is the equation $2x+2y=z+3w$ studied by Ruzsa \cite{Ruz}: the solution-free sets of Hametner and Solymosi \cite{HS}, combined with \cite[Proposition 4.14]{GL}, give exponent $1.5608$ in the $(9,5)$-problem. Very recently, Vajpeyi \cite{Vaj} reached $f_3(n,9,5)=\Omega(n^{5/3})$ by means of norm graphs.

Our first result shows that if the field contains three distinct cube roots of unity, then every large cap provides a dense construction.

\begin{theorem}\label{thm:triple}
Let $q\equiv 1\pmod 3$ be a prime power, and suppose that there exists a cap of size $M$ in $\AG(d,q)$. Then
\[ f_3(n,9,5)\ \ge\ \ex^{(3)}(n,\{\T,\W\})=\Omega\left(n^{1+\frac{\log_q M}{d}}\right). \]
In particular, Glynn's cap in $\AG(5,4)$ provides
\[ f_3(n,9,5)=\Omega(n^{\theta}),\qquad \theta=1+\frac{\log_4 120}{5}>1.69. \]
\end{theorem}

The theorem gives a common improvement of the previous lower bounds on the linear Tur\'an number of the wicket and in the $(9,5)$-problem.

\begin{corollary}\label{cor:wicket}
There are linear triple systems on $n$ vertices with $\Omega(n^{1.69})$ edges which contain neither a triangle nor a wicket. In particular,
\[ \ex^{(3)}(n,\W)=\Omega(n^{1.69}), \]
and the constant $c$ in the case $u=9$ of Conjecture~\ref{conj:GL} is at most $0.3094$.
\end{corollary}

This improves the exponent $1.544$ of F\"uhrer and Solymosi \cite{FS} for the wicket, and the exponents $1.5608$ and $5/3$ mentioned above for the $(9,5)$-problem.

Let us explain the key ingredient which enables us to go beyond the result of \cite{FS}. In both constructions the vertex classes are three copies of $\F_q^d$ indexed by a set $A\subseteq\F_q$ of three labels, and the edges consist of the points $\mathbf{x}+a\mathbf{s}$, $a\in A$, where $\mathbf{s}$ is from a cap $S$. Every wicket determines a permutation of the labels without fixed points, as each row meets the two columns in different classes. In \cite{FS} we have $q=3$ and $A=\F_3$, so these permutations are the translations $a\mapsto a+c$. In this case there are wickets with two parallel columns and three parallel rows for every $S$ with $|S|\ge2$. These were removed by a random colouring of the edges, at the cost of a factor of order $|S|^{1/4}$. Hence caps of size $q^{\mu d}$ provide only the exponent $1+\frac34\mu$. If $q\equiv1\pmod3$ and $A$ consists of the three cube roots of unity, then the permutations are the multiplications $a\mapsto\lambda a$ with $\lambda^3=1$, $\lambda\neq1$. It turns out that now every wicket, including those with parallel edges, would yield three collinear points of $S$. Thus there is nothing to remove, and we get the exponent $1+\mu$. This is why we obtain a better bound, although the known caps are denser over $\F_3$, where $\mu\approx0.726$, than over $\F_4$, where $\mu\approx0.691$.

The elliptic paraboloid of $\AG(3,7)$ is a cap of size $49$, so the exponent $5/3$ is an immediate consequence as well. We obtained this bound earlier, independently of \cite{Vaj}. The hypergraphs we construct are $3$-partite. Note that Theorem~\ref{thm:triple} loses nothing when one passes from caps to triple systems, hence it can also be read in the opposite direction.

\begin{corollary}\label{cor:reverse}
If $f_3(n,9,5)=O(n^{2-c})$ holds for some $c>0$, then every cap in $\AG(d,q)$ has size at most $q^{(1-c)d}$ for every prime power $q\equiv1\pmod3$.
\end{corollary}

In other words, the case $u=9$ of Conjecture~\ref{conj:GL} would imply an exponential upper bound for caps in $\AG(d,4)$ or $\AG(d,7)$, a statement which was a well-known open problem until the breakthrough of Croot, Lev and Pach \cite{CLP} and of Ellenberg and Gijswijt \cite{EG}. A similar implication for $\AG(d,3)$, with a loss in the exponent, was pointed out in \cite{FS}.  

For larger uniformity it is not enough that $S$ is a cap (see Remark~\ref{rem:F4}), and we need another idea. Still, the exponent $5/3$ can be extended to every $r$ by a short geometric proof.

\begin{theorem}\label{thm:fivethirds}
For every fixed $r\ge 4$ we have $\ex^{(r)}(n,\{\T,\W\})=\Omega_r(n^{5/3})$. Consequently, $f_r(n,5r-6,5)=\Omega_r(n^{5/3})$.
\end{theorem}
 
The exponent $5/3$ can be improved for every $r$. The following statement is the analogue of Theorem~\ref{thm:triple} for $r\ge4$: any cap which is denser than the paraboloid gives a better exponent.

\begin{theorem}\label{thm:general}
Let $r\ge4$, and let $q$ be a prime with $q\ge128r^5$, or $q=7$ if $r=4$. If there is a cap of size $M>q^{2d/3}$ in $\AG(d,q)$, then
\[ f_r(n,5r-6,5)\ \ge\ \ex^{(r)}(n,\{\T,\W\})=\Omega_r\left(n^{\frac53+\varepsilon}\right),\qquad\text{where }\ \varepsilon=\frac{\log_q M-\frac{2d}{3}}{d+6q^{2d+2}}>0 . \]
Such caps exist in $\AG(6,q)$ for every $q$. Hence $f_r(n,5r-6,5)=\Omega_r(n^{5/3+\varepsilon_r})$ holds with some $\varepsilon_r>0$ for every fixed $r\ge4$.
\end{theorem}

\paragraph{Outline.} All of our hypergraphs are obtained from the same construction. The vertex classes are copies of a vector space over a finite field $\F_q$, indexed by a set $A\subset \F_q$ of \emph{labels}, and the edges are lines whose directions belong to a cap $S$. The cap property excludes triangles. A wicket yields five points of $S$ which are the affine image of a certain planar point set determined by the labels. There is a unique conic through this planar set, and its points at infinity correspond to the fixed points of a projectivity of the projective line which maps labels to labels. We choose the labels so that this conic is never a parabola, and we use caps in which any five coplanar points lie on a parabola.

Our paper is organised as follows. In Section~\ref{sec:triple} we introduce the construction and prove Theorem~\ref{thm:triple} and Corollary~\ref{cor:reverse}. In Section~\ref{sec:parabolic} we describe the conics belonging to wickets, choose the labels, and prove Theorem~\ref{thm:fivethirds}. Section~\ref{sec:lift} is devoted to the proof of Theorem~\ref{thm:general}. 

\section{The construction and triple systems}\label{sec:triple}

Throughout the paper $\AG(d,q)$ and $\PG(d,q)$ denote the $d$-dimensional affine and projective space over the finite field $\F_q$, and we identify $\AG(d,q)$ with $\F_q^d$. A quadratic form is \emph{anisotropic} if it has no nontrivial zero. The \emph{rank} of an affine map is the rank of its linear part. Vectors are denoted by boldface letters, scalars by ordinary ones.

We start with the reduction to triangles and wickets. For $r=3$ the following statement appears in \cite{FS} for $3$-partite hypergraphs and in \cite{Vaj} in general. We include a short proof which works for every $r$.

\begin{lemma}\label{lem:five}
Let $r\geq 3$. If five edges of a linear $r$-uniform hypergraph are contained in a set of $5r-6$ vertices, then they contain a triangle or form a wicket.
\end{lemma}

\begin{proof}
Suppose that there is no triangle. Let $d(v)$ denote degree of $v$ in the hypergraph restricted to the five hyperedges.  If  $d(v)\ge 3$ for some vertex $v$, then the support of the 5 edges is at least $d(v)(r-1)+1+(5-d(v))(r-1)-1=5r-5,$ a contradiction. Indeed, the edges not incident to the star centered at $v$ contribute to the support by at least $r-1$ vertices due to the triangle-freeness, minus the number of their common intersections. As $(5-d(v))\le2$, the number of common intersections is at most $1$.
  Hence $d(v)\le2$ for every $v$. Consider the line graph of the hyperedges. It is triangle-free. By Mantel's theorem, a triangle-free graph on five vertices has at most $6$ edges, with equality only for $K_{2,3}$. This is exactly the intersection graph of the wicket.
\end{proof}

\begin{construction}\label{constr}
Let $A\subseteq \F_q$ be a set of $r\ge3$ labels, and let $S\subseteq \F_q^d$. Let $\cH(A,S)$ be the $r$-partite $r$-uniform hypergraph on the vertex set $A\times \F_q^d$ with edges
\[ E(\mathbf{x},\mathbf{s})=\{(a,\mathbf{x}+a\mathbf{s}): a\in A\},\qquad \mathbf{x}\in \F_q^d,\ \mathbf{s}\in S. \]
We refer to $\mathbf{s}$ as the \emph{direction} of the edge $E(\mathbf{x},\mathbf{s})$.
\end{construction}

Two vertices from different classes determine both $\mathbf{x}$ and $\mathbf{s}$. Therefore $\cH(A,S)$ is a linear hypergraph with $rq^d$ vertices and $q^d|S|$ edges, and edges of the same direction are disjoint.

\begin{lemma}\label{lem:triangle}
If $S$ is a cap, then $\cH(A,S)$ does not contain a triangle.
\end{lemma}

\begin{proof}
Suppose that $E(\mathbf{x}_i,\mathbf{s}_i)$, $i=1,2,3$, form a triangle, where the first and second, the second and third, and the third and first edges meet in vertices of label $c$, $a$ and $b$, respectively. Then $a,b,c$ are distinct, and so are the directions. Adding up $\mathbf{x}_1+c\mathbf{s}_1=\mathbf{x}_2+c\mathbf{s}_2$, $\mathbf{x}_2+a\mathbf{s}_2=\mathbf{x}_3+a\mathbf{s}_3$ and $\mathbf{x}_3+b\mathbf{s}_3=\mathbf{x}_1+b\mathbf{s}_1$ we get
$(c-b)\mathbf{s}_1+(a-c)\mathbf{s}_2+(b-a)\mathbf{s}_3=\mathbf{0}$.
The coefficients are nonzero with zero sum, so $\mathbf{s}_1,\mathbf{s}_2,\mathbf{s}_3$ are collinear, a contradiction.
\end{proof}

Consider now a wicket in $\cH(A,S)$ with columns $E(\mathbf{x},\mathbf{s})$, $E(\mathbf{y},\mathbf{t})$ and rows $E(\mathbf{z}_i,\mathbf{u}_i)$, $i=1,2,3$. Suppose that the $i$th row meets the first column in a vertex of label $a_i$ and the second one in a vertex of label $b_i$. Then $\mathbf{z}_i+a_i\mathbf{u}_i=\mathbf{x}+a_i\mathbf{s}$ and $\mathbf{z}_i+b_i\mathbf{u}_i=\mathbf{y}+b_i\mathbf{t}$, and with the notation $\mathbf{d}=\mathbf{y}-\mathbf{x}$ we obtain
\begin{equation}\label{eq:rows}
(b_i-a_i)\mathbf{u}_i=\mathbf{d}+b_i\mathbf{t}-a_i\mathbf{s}\qquad(i=1,2,3).
\end{equation}
Here $a_1,a_2,a_3$ are distinct, $b_1,b_2,b_3$ are distinct and $a_i\ne b_i$ for every $i$. Note that $a_i=b_j$ is allowed for $i\neq j$. This motivates the following definition.

\begin{definition}\label{def:pattern}
A \emph{wicket pattern} in $A$ is an injective map $\sigma$ from a $3$-element subset of $A$ to $A$ such that $\sigma(a)\ne a$ for every $a$ in its domain.
\end{definition}

Thus every wicket of $\cH(A,S)$ determines a wicket pattern $\sigma$ in $A$ by $\sigma(a_i)=b_i$, $i=1,2,3$.

\begin{lemma}\label{lem:product}
Let $S\subseteq \F_q^d$ be a cap and $A\subseteq \F_q$, $|A|=r$. If $\cH(A,S^h)$ is $\W$-free for every $h\ge1$, then
\[ \ex^{(r)}(n,\{\T,\W\})=\Omega\left(n^{1+\frac{\log_q|S|}{d}}\right). \]
\end{lemma}

\begin{proof}
The set $S^h$ is a cap, since the projections of three distinct collinear points to a factor are either distinct and collinear, or all equal. Thus $\cH(A,S^h)$ is a linear $\{\T,\W\}$-free hypergraph with $rq^{dh}$ vertices and $(q^d|S|)^h$ edges. The ratio of consecutive vertex numbers is constant, so for the other values of $n$ we can add isolated vertices.
\end{proof}

\begin{proposition}\label{prop:F4}
Let $q\equiv1\pmod3$ be a prime power, and let $A=\{a\in\F_q: a^3=1\}$ be the set of cube roots of unity. If $S$ is a cap in $\AG(d,q)$, then $\cH(A,S)$ contains neither a triangle nor a wicket.
\end{proposition} 

\begin{proof}
There is no triangle by Lemma~\ref{lem:triangle}. Suppose that there is a wicket. Its wicket pattern is a permutation of the three elements of $A$ without fixed points, so it is of the form $a\mapsto\lambda a$ with some $\lambda\in A\setminus\{1\}$. By \eqref{eq:rows},
\[ \mathbf{u}_i=\frac{\lambda \mathbf{t}-\mathbf{s}}{\lambda-1}+\frac{1}{a_i}\cdot\frac{\mathbf{d}}{\lambda-1}\qquad (i=1,2,3). \]
If $\mathbf{d}\ne\mathbf{0}$, then $\mathbf{u}_1,\mathbf{u}_2,\mathbf{u}_3$ are three distinct collinear points of $S$, a contradiction. If $\mathbf{d}=\mathbf{0}$, then $\mathbf{u}_1=\mathbf{u}_2=\mathbf{u}_3=\mathbf{u}$ with $\mathbf{s}=\lambda \mathbf{t}+(1-\lambda)\mathbf{u}$. Since $S$ is a cap, we get $\mathbf{s}=\mathbf{t}=\mathbf{u}$, so the two columns coincide, a contradiction.
\end{proof}

\begin{remark}\label{rem:avoiding}
The proof of Proposition~\ref{prop:F4} uses less than the cap property. Following Csajb\'ok and Nagy \cite{CsN}, we call a set $S\subseteq\F_q^d$ \emph{$(\lambda_1,\lambda_2)$-avoiding} if $\mathbf{s}=\lambda_1\mathbf{t}+\lambda_2\mathbf{u}$ has no solution with distinct $\mathbf{s},\mathbf{t},\mathbf{u}\in S$. Caps are exactly the sets which are $(\lambda_1,\lambda_2)$-avoiding for all pairs with $\lambda_1+\lambda_2=1$, see \cite[Proposition 2.10]{CsN}. Let $A$ be the set of cube roots of unity and $\lambda\in A\setminus\{1\}$. Then $\cH(A,S)$ contains neither a triangle nor a wicket if and only if $S$ is both $(\lambda,1-\lambda)$-avoiding and $(-\lambda,-\lambda^2)$-avoiding. For $q=4$ and $q=7$ these sets are exactly the caps, but for primes $q\ge13$ the condition is weaker. For example, $S$ may contain three-term arithmetic progressions.
\end{remark}

\begin{proof}[Proof of Theorem~\ref{thm:triple} and Corollary~\ref{cor:reverse}]
Let $S$ be a cap of size $M$ in $\AG(d,q)$. Every power $S^h$ is a cap, so the first statement of the theorem follows from Proposition~\ref{prop:F4} and Lemma~\ref{lem:product}. Glynn's cap \cite{Glynn} consists of $126$ points of $\PG(5,4)$, and $120$ of them are outside a suitable hyperplane \cite{EBsurvey,Edel}. This gives the second statement.

As for the corollary, $\cH(A,S^h)$ shows that $q^{dh}M^h\le c_0\left(3q^{dh}\right)^{2-c}$ for every $h$, where $c_0$ does not depend on $h$. Taking $h$th roots and letting $h\to\infty$ we get $M\le q^{(1-c)d}$.
\end{proof}

\begin{remark}\label{rem:EG}
By the theorem of Ellenberg and Gijswijt \cite{EG}, applied to the equation $\mathbf{x}+\omega\mathbf{y}+\omega^2\mathbf{z}=\mathbf{0}$ with $\omega\in\F_4\setminus\{0,1\}$, a cap in $\AG(d,4)$ has at most $3\cdot 3.6108^{d}$ points. Hence caps over $\F_4$ cannot give an exponent larger than $1.9262$. Conversely, by Corollary~\ref{cor:reverse}, any upper bound on $f_3(n,9,5)$ with a smaller exponent would improve the Ellenberg--Gijswijt bound over $\F_4$. F\"uhrer and Solymosi \cite{FS} noted that an upper bound $\ex^{(3)}(n,\W)=O(n^{2-c})$ would bound the size of caps in $\AG(d,3)$ by $3^{\frac43(1-c)d}$. This beats the bound of \cite{EG} only if $2-c<1.6919$, so by Theorem~\ref{thm:triple} there is hardly any room left for an improvement over $\F_3$ in this way.
\end{remark}

\begin{remark}\label{rem:Tyrrell}
Powers of a fixed cap are never optimal here, as it was shown by Hametner and Tyrrell \cite{HT}. In our case the extended product construction of Edel \cite{Edel}, developed further by Tyrrell \cite{Tyr}, provides an explicit improvement. Let $K\subset\F_4^5$ be the affine part of Glynn's cap, and let $\langle\mathbf{e}_0\rangle,\dots,\langle\mathbf{e}_5\rangle$ be its six points at infinity. These span a $3$-dimensional subspace, and $K$ can be translated so that it is disjoint from this subspace. Put $A_1=K\times K$, $A_2=\omega K\times\omega^2K$ and $T=\{(a\mathbf{e}_i,b\mathbf{e}_j): a,b\in\F_4\setminus\{0\},\ ab\ne1,\ 0\le i,j\le5\}$. One can check that $\bigcup_{j=1}^{h}A_1^{\,j-1}\times T\times A_2^{\,h-j}$ is a cap of size $216h\cdot120^{2(h-1)}$ in $\AG(10h,4)$. For $h=181$ this gives an exponent larger than $1.691$ instead of one smaller than $1.6907$ in Theorem~\ref{thm:triple}. We omit the details.
\end{remark}

\begin{remark}\label{rem:F4}

Proposition~\ref{prop:F4} does not extend to an arbitrary label set. If $a_i\mapsto a_i+c$, $i=1,2,3$, is a wicket pattern in $A$ for some $c\ne0$, and $\mathbf{s},\mathbf{u}\in S$ are distinct, then the columns $E(\mathbf{0},\mathbf{s})$, $E(c(\mathbf{u}-\mathbf{s}),\mathbf{s})$ and the rows $E(a_i(\mathbf{s}-\mathbf{u}),\mathbf{u})$ form a wicket. This happens for $A=\F_4$, and also for $A=\{0,1,2,3\}\subset\F_p$. Thus for $r\ge4$ both the labels and the cap must be chosen with care.
\end{remark}

\section{Parabolic caps and the exponent \texorpdfstring{$5/3$}{5/3}}\label{sec:parabolic}

From now on $q\ge7$ is a prime. Note that every binary quadratic form over $\F_q$ is a product of two linear forms over $\F_{q^2}$.

Take a wicket in $\cH(A,S)$ with the notation of \eqref{eq:rows}, let $\sigma$ be its wicket pattern, and consider the point set
\begin{equation}\label{eq:P}
\cP=\{(0,0),\,(0,1)\}\cup\left\{\left(\frac{1}{b_i-a_i},\frac{b_i}{b_i-a_i}\right): i=1,2,3\right\}\subset \F_q^2.
\end{equation}
By \eqref{eq:rows}, the affine map
\begin{equation}\label{eq:map}
\varphi(X,Y)=\mathbf{s}+X \mathbf{d}+Y(\mathbf{t}-\mathbf{s})
\end{equation}
maps the points of $\cP$ to $\mathbf{s},\mathbf{t},\mathbf{u}_1,\mathbf{u}_2,\mathbf{u}_3$, in this order. Observe that $P$ depends only on the wicket pattern $\sigma$, and not on the cap. For the last three points we have $a_i=(Y-1)/X$ and $b_i=Y/X$, so the five points are distinct. They are not collinear, since only the first two lie on the line $X=0$.

There is a unique projectivity
$g(z)=\frac{\alpha z+\beta}{\gamma z+\delta}$
of the projective line $\PG(1,\F_q)=\F_q\cup\{\infty\}$ extending $\sigma$, that is, $g(a_i)=b_i$ for $i=1,2,3$. Since $a_i\ne b_i$, it is not the identity, so it has one or two fixed points in $\PG(1,\F_{q^2})$.

\begin{lemma}\label{lem:conic}
Up to a scalar factor there is a unique nonzero polynomial of degree at most $2$ vanishing on $\cP$, namely
\[ C(X,Y)=\gamma Y(Y-1)+\delta XY-\alpha X(Y-1)-\beta X^2. \]
If $g$ has two distinct fixed points in $\PG(1,\F_{q^2})$, then the quadratic part of $C$ is not a scalar multiple of the square of a linear form.
\end{lemma}

\begin{proof}
The polynomials of degree at most $2$ vanishing at $(0,0)$ and $(0,1)$ are those of the form $C$ with arbitrary coefficients. For $X\ne0$, dividing by $X^2$ we see that such a polynomial vanishes at $(X,Y)$ if and only if $\gamma ab+\delta b-\alpha a-\beta=0$ holds with $a=(Y-1)/X$ and $b=Y/X$. Suppose that this holds for all the pairs $(a_i,b_i)$, and not all the coefficients are zero. If $\alpha\delta=\beta\gamma$, then the left-hand side factorises into a polynomial of $a$ and a polynomial of $b$ of degree at most $1$, so it vanishes for at most two of the pairs $(a_i,b_i)$, a contradiction. Otherwise the equation means $g(a_i)=b_i$, which determines the coefficients up to a scalar factor. Finally, the zeros $z=Y/X$ of the quadratic part $\gamma Y^2+(\delta-\alpha)XY-\beta X^2$ are exactly the fixed points of $g$.
\end{proof}

\begin{definition}
A set $A\subseteq \F_q$ is \emph{translation-free} if for every wicket pattern $\sigma$ in $A$, the projectivity extending $\sigma$ has two distinct fixed points in $\PG(1,\F_{q^2})$.
\end{definition}

The name is explained by the fact that a projectivity with only one fixed point is conjugate to a translation $z\mapsto z+c$, see the proof below and Remark~\ref{rem:F4}.

\begin{lemma}\label{lem:good}
The set $\{0,1,2,4\}\subset\F_7$ is translation-free. If $r\ge3$ and $q\ge128r^5$ is a prime, then there is a translation-free set of size $r$ in $\F_q$.
\end{lemma}

\begin{proof}
Let $g$ be a projectivity over $\F_q$ with exactly one fixed point in $\PG(1,\F_{q^2})$. This point is the double root of a quadratic form over $\F_q$, so it belongs to $\PG(1,\F_q)$. Moving it to $\infty$ we see that $g$ is conjugate to a translation $z\mapsto z+c$, $c\ne0$. Hence $g$ permutes the other points in one cycle of length $q\ge7$, and the number of such projectivities is $q^2-1$. If $g$ extends a wicket pattern $\sigma$, then the three arcs $a\to\sigma(a)$ form $j$ disjoint directed paths on altogether $3+j$ labels, where $1\le j\le3$.

If there are only four labels, then $j=1$ and $A=\{a,g(a),g^2(a),g^3(a)\}$. Thus this quadruple is projectively equivalent to $(0,1,2,3)$, whose cross-ratio
$\frac{(x_1-x_3)(x_2-x_4)}{(x_1-x_4)(x_2-x_3)}$ is $4/3=6$ in $\F_7$. However, the cross-ratio of $(0,1,2,4)$ is $5$, and reordering the elements we obtain only the values $5$ and $3$, as $\{3,5\}$ is closed under $\lambda\mapsto1/\lambda$ and $\lambda\mapsto1-\lambda$.

For the second statement, choose every element of $\F_q$ independently with probability $p=2r/q$. For a fixed $g$ as above, there are at most $\binom{2}{j-1}q^j$ wicket patterns forming $j$ paths, since we can prescribe the lengths of the paths and then choose their starting points. The expected number of wicket patterns in the random set which are extended by some such $g$ is therefore at most
\[ q^2\sum_{j=1}^{3}\binom{2}{j-1}q^jp^{3+j}=q^3p^4(1+qp)^2=\frac{(2r)^4(1+2r)^2}{q}<r. \]
As the expected number of chosen elements is $2r$, in some outcome more than $r$ elements remain after we remove one label from each of these wicket patterns. Any $r$ of the remaining elements form a translation-free set.
\end{proof}

Five points of an affine plane over $\F_q$, no three of them collinear, lie on a unique conic, also over $\F_{q^2}$. Indeed, for each point there are two lines covering the other four but not this one, so the points impose independent conditions on the $6$-dimensional space of polynomials of degree at most $2$. This conic is nonsingular, since two lines cover at most four of the points.

\begin{definition}\label{def:parabolic}
A nonsingular conic of an affine plane over $\F_q$ is a \emph{parabola} if its quadratic part is a scalar multiple of the square of a linear form. A cap $S$ in $\AG(d,q)$ is \emph{parabolic} if any five distinct coplanar points of $S$ lie on a parabola.
\end{definition}

In projective terms, parabolas are the conics touching the line at infinity, so the notion is affine invariant. We will use the following simple observation several times.

\begin{lemma}\label{lem:rank}
Let $\Pi$ be an affine plane over $\F_q$ and let $\psi:\Pi\to \F_q^d$ be an affine map which maps five points of $\Pi$, no three of them collinear, into a cap. Then the rank of $\psi$ is $0$ or $2$. Consequently, the product of parabolic caps is a parabolic cap.
\end{lemma}

\begin{proof}
If the rank is $1$, then the five points are mapped to at most two points of a line, so they are covered by two parallel lines, which is impossible. For the second statement, take five distinct points of the product on a plane $\Pi$. The projections of $\Pi$ to the factors have rank $0$ or $2$, and not all of them are constant. A projection of rank $2$ is injective on $\Pi$, and the images of the five points lie on a parabola.
\end{proof}

\begin{proposition}\label{prop:parabolic}
If $A\subseteq \F_q$ is a translation-free set and $S\subseteq\AG(d,q)$ is a parabolic cap, then $\cH(A,S)$ is $\W$-free.
\end{proposition}

\begin{proof}
Suppose that there is a wicket, and consider the map $\varphi$ of \eqref{eq:map}, for which $\varphi(\cP)\subseteq S$. If $\varphi$ has rank $2$, then $\varphi(\cP)$ consists of five distinct coplanar points of $S$. They lie on a parabola, and so does $\cP$. If $\varphi$ has rank $1$, then $\varphi(\cP)$ has at most two points, so $\cP$ is covered by two parallel lines. In both cases there is a polynomial of degree $2$ vanishing on $\cP$ whose quadratic part is a scalar multiple of the square of a linear form, which contradicts Lemma~\ref{lem:conic}. Finally, if $\varphi$ is constant, then $\mathbf{d}=\mathbf{0}$ and $\mathbf{s}=\mathbf{t}$, so the two columns coincide, a contradiction.
\end{proof}

Hence our goal is to find large parabolic caps. Let $\nu$ be a nonsquare in $\F_{q^2}$, and consider the elliptic paraboloid
\[ N=\{(\mathbf{u},Q(\mathbf{u})):\mathbf{u}\in \F_{q^2}^{\,2}\}\subset \F_{q^2}^{\,3},\qquad\text{where } Q(\mathbf{u})=u_1^2-\nu u_2^2. \]
The quadratic form $Q$ is anisotropic over $\F_{q^2}$. We remark that the norm graphs used by Vajpeyi \cite{Vaj} for $r=3$ are closely related to $N$, and his paper also contains a conic criterion.

\begin{proposition}\label{prop:paraboloid}
The set $N$, considered as a subset of $\F_{q^2}^{\,3}\cong\AG(6,q)$, is a parabolic cap of size $q^4$.
\end{proposition}

\begin{proof}
Consider a line of $\F_{q^2}^{\,3}$ with direction $(\mathbf{v},w)\in \F_{q^2}^{\,2}\times \F_{q^2}$. If $\mathbf{v}=\mathbf{0}$, then it meets $N$ in one point, otherwise the common points correspond to the roots of a quadratic polynomial with leading coefficient $Q(\mathbf{v})\ne0$. So $N$ is a cap over $\F_{q^2}$, and thus over $\F_q$ as well.

Take five distinct points of $N$ on a plane over $\F_q$, and parametrise the plane by $\mathbf{z}\in \F_q^2$ as $(\mathbf{u}_0+L\mathbf{z},\,h(\mathbf{z}))$, where $L:\F_q^2\to \F_{q^2}^{\,2}$ is linear and $h:\F_q^2\to \F_{q^2}$ is affine. The parameters of the five points are zeros of the polynomial $p(\mathbf{z})=Q(\mathbf{u}_0+L\mathbf{z})-h(\mathbf{z})$ over $\F_{q^2}$. If $L=0$, then $h$ is constant on the five points, hence everywhere, which is impossible. Thus $L\ne0$, and the quadratic part $Q(L\mathbf{z})$ of $p$ is not zero as $Q$ is anisotropic. By uniqueness, $p$ is a scalar multiple of the equation $C$ of the conic over $\F_q$ through the five parameters. Extend $L$ to an $\F_{q^2}$-linear map $\F_{q^2}^{\,2}\to \F_{q^2}^{\,2}$. If it had rank $2$, then $Q(L\mathbf{z})$ would be anisotropic over $\F_{q^2}$, although the quadratic part of $C$ has a nontrivial zero over $\F_{q^2}$. So $L$ has rank $1$, and $Q(L\mathbf{z})$ is a scalar multiple of the square of a linear form. Hence the quadratic part of $C$ has zero discriminant, and the conic is a parabola.
\end{proof}

\begin{proof}[Proof of Theorem~\ref{thm:fivethirds}]
Let $q\ge 128r^5$ be a prime, and let $A\subset\F_q$ be a translation-free set of size $r$. By Lemma~\ref{lem:rank} and Propositions~\ref{prop:parabolic} and \ref{prop:paraboloid}, $\cH(A,N^h)$ is $\W$-free for every $h$. Thus Lemma~\ref{lem:product} gives the exponent $1+\frac{4}{6}=\frac53$.
\end{proof}

\section{Lifting caps by tangents}\label{sec:lift}

The paraboloid $N$ has $q^{2D/3}$ points in dimension $D=6$. To exceed the exponent $5/3$, we start from a cap $B$ in $\AG(d,q)$ with more than $q^{2d/3}$ points, which is not necessarily parabolic. Above each point of $B$ we put a product of copies of the paraboloid, in such a way that the ratio $|B|/q^{2d/3}$ is preserved. The five-point configurations of $B$ are excluded by the tangents of their conics. A nonsingular conic through five given points of an affine plane has $q+1$ points in its projective closure, at most two of them at infinity. As $q\ge7$, \emph{the conic has a tangent at an affine point different from the five given points}, and this tangent avoids all five points.

\begin{lemma}[Tangent lifting]\label{lem:lift}
Let $B\subset\AG(d,q)$ be a cap, and let $m=q^{2d+2}$. Then there is a parabolic cap $S\subset\AG(d+6m,q)$ of size $|B|q^{4m}$.
\end{lemma}

\begin{proof}
There are $m$ pairs $(w,v)$ of affine functions $\F_q^d\to\F_q$. For each pair we take a separate copy of $\F_{q^2}^{\,3}\cong\F_q^6$, and above $\mathbf{b}\in B$ we put the set
\[ H_{\mathbf{b}}^{(w,v)}=\begin{cases} \{(\mathbf{u},z)\in \F_{q^2}^{\,2}\times \F_{q^2}:\ Q(\mathbf{u})=w(\mathbf{b})z+v(\mathbf{b})\} & \text{if } w(\mathbf{b})\ne0,\\ N & \text{if } w(\mathbf{b})=0\end{cases} \]
in this copy. If $w(\mathbf{b})\neq0$, this is the graph of $(Q(\mathbf{u})-v(\mathbf{b}))/w(\mathbf{b})$, so every $H_{\mathbf{b}}^{(w,v)}$ is an affine image of $N$, and hence a parabolic cap of size $q^4$. Let $S$ consist of the points $(\mathbf{b},(\mathbf{h}_{w,v}))$, where $\mathbf{b}\in B$ and $\mathbf{h}_{w,v}\in H_{\mathbf{b}}^{(w,v)}$ for every pair $(w,v)$. Then $|S|=|B|q^{4m}$. If three distinct points of $S$ are collinear, then their projections to $\F_q^d$ coincide, since $B$ is a cap. But the points of $S$ above a fixed $\mathbf{b}$ form a product of caps, so $S$ is a cap.

Take five distinct points $P_1,\dots,P_5$ of $S$ on a plane $\Pi$. By Lemma~\ref{lem:rank}, the projection $\psi:\Pi\to\F_q^d$ has rank $0$ or $2$. If it is constant, then $P_1,\dots,P_5$ lie in a product of parabolic caps, so they lie on a parabola by Lemma~\ref{lem:rank}. We show that rank $2$ is impossible.

Suppose that $\psi$ is injective. Then $\psi(P_1),\dots,\psi(P_5)$ are five points of $B$ on a plane $\Pi'$, no three of them collinear. Let $\ell$ be a tangent of the conic through these five points at an affine point $P_0\in\Pi'$, which avoids $\psi(P_1),\dots,\psi(P_5)$. Choose affine coordinates on $\Pi'$ in which $P_0$ is the origin and $\ell$ is the line $w=0$, and extend these coordinate functions to affine functions $w,v$ on $\F_q^d$. Composing with $\psi$, we use $(w,v)$ as coordinates on $\Pi$. If $C(w,v)=0$ is the equation of the conic, then $C(0,v)=cv^2$ for some $c\ne0$, because the conic touches the line $w=0$ at the origin.

Consider the copy belonging to the pair $(w,v)$. The points $P_1,\dots,P_5$ satisfy $w\ne0$, hence $Q(\mathbf{u})=wz+v$ holds at each of them, where the coordinates $\mathbf{u}$ and $z$ of this copy are affine functions of $(w,v)$ on $\Pi$. Therefore $Q(\mathbf{u}(w,v))-w\,z(w,v)-v$ is a polynomial of degree at most $2$ vanishing at $P_1,\dots,P_5$, so it equals $\lambda C(w,v)$ for some $\lambda\in \F_{q^2}$. For $w=0$ we obtain
\[ Q(\mathbf{u}(0,v))=v+\lambda c v^2. \]
Setting $v=0$ gives $\mathbf{u}(0,0)=\mathbf{0}$, because $Q$ is anisotropic. Hence $\mathbf{u}(0,v)=v\,\mathbf{u}'$ for some $\mathbf{u}'\in \F_{q^2}^{\,2}$, and the left-hand side is $v^2Q(\mathbf{u}')$. This contradicts the linear term on the right-hand side.
\end{proof}

Note that the proof excludes \emph{every} five-point configuration whose projection to $\F_q^d$ is injective, so no property of $B$ other than being a cap is needed.

\begin{lemma}\label{lem:base}
For every prime power $q$ there is a cap of size $q^4+q^2-1$ in $\AG(6,q)$.
\end{lemma}

\begin{proof}
We use a construction of Edel and Bierbrauer \cite{EB,Edel}. Let $R$ be an anisotropic binary quadratic form over $\F_q$, let $U=\{(\mathbf{x},R(\mathbf{x})):\mathbf{x}\in \F_q^2\}\subset \F_q^3$ and $\mathbf{e}=(0,0,1)$. Consider the following subsets of $\PG(6,q)$, where the coordinates are grouped as $1+3+3$:
\[ \mathcal K_1=\{(1,\mathbf{a},\mathbf{b})\},\qquad \mathcal K_2=\{(0,\mathbf{e},\mathbf{b})\},\qquad \mathcal K_3=\{(0,\mathbf{a},\mathbf{e})\}\qquad(\mathbf{a},\mathbf{b}\in U). \]
Each $\mathcal K_i$ is a cap, and we claim that so is their union. Note that the difference of two points of $U$ is never a nonzero multiple of $\mathbf{e}$. The sets $\mathcal K_2$ and $\mathcal K_3$ are in the hyperplane at infinity, and the line joining two points of $\mathcal K_1$ meets this hyperplane in the point $(0,\mathbf{a}-\mathbf{a}',\mathbf{b}-\mathbf{b}')$, which is not in $\mathcal K_2\cup\mathcal K_3$ by this observation. If $(0,\mathbf{a},\mathbf{e})\in\mathcal K_3$ is on the line joining $(0,\mathbf{e},\mathbf{b}),(0,\mathbf{e},\mathbf{b}')\in\mathcal K_2$, then $\mathbf{a}$ is a multiple of $\mathbf{e}$, thus $\mathbf{a}=\mathbf{0}$ and $\mathbf{e}$ is a multiple of $\mathbf{b}-\mathbf{b}'$, a contradiction. The remaining case is symmetric.

The union has $q^4+2q^2$ points. The hyperplane where the last coordinate of the middle block vanishes contains the $q^2$ points of $\mathcal K_1$ with $\mathbf{a}=\mathbf{0}$ and one point of $\mathcal K_3$, as $R$ is anisotropic. Deleting it, we obtain a cap of size $q^4+q^2-1$ in an affine space of dimension $6$.
\end{proof}

\begin{proof}[Proof of Theorem~\ref{thm:general}]
By Lemma~\ref{lem:good}, $\F_q$ contains a translation-free set $A$ of size $r$. Let $B$ be a cap of size $M>q^{2d/3}$ in $\AG(d,q)$. Lemma~\ref{lem:lift} provides a parabolic cap $S$ of size $Mq^{4m}$ in $\AG(d+6m,q)$, where $m=q^{2d+2}$. By Lemma~\ref{lem:rank} and Proposition~\ref{prop:parabolic}, $\cH(A,S^h)$ is $\W$-free for every $h$, so Lemma~\ref{lem:product} gives the exponent
\[ 1+\frac{\log_q M+4m}{d+6m}=\frac53+\frac{\log_q M-\frac{2d}{3}}{d+6m}. \]
Finally, Lemma~\ref{lem:base} provides such a cap for $d=6$.
\end{proof}

\noindent \textbf{Declaration on the use of AI tools.}
The ideas leading to Theorem~\ref{thm:triple}, namely the use of caps together with a suitable choice of three labels, were developed by the authors without the use of large language models. ChatGPT (Astra 6.2, OpenAI) was used to search for the best cap to which the theorem can be applied, and, after prompting by the authors, it suggested the improvement over the exponent $5/3$ in Theorem~\ref{thm:general}. Claude (Anthropic) was used in  editing and improving the text.   The authors have checked all statements, proofs and references, and take full responsibility for the content of the paper.

\end{document}